\documentclass[final,3p]{elsarticle}
\usepackage[T1]{fontenc}
\usepackage{lmodern}
\usepackage{amsmath,amssymb,amsthm}
\usepackage{booktabs,microtype}
\usepackage[colorlinks=true, citecolor=blue, linkcolor=blue, urlcolor=blue]{hyperref}
\newtheorem{theorem}{Theorem}[section]
\newtheorem{lemma}[theorem]{Lemma}
\newtheorem{proposition}[theorem]{Proposition}
\newtheorem{corollary}[theorem]{Corollary}
\newcommand{\Z}{\mathbb Z}
\newcommand{\word}[1]{\textsf{#1}}
\newcommand{\evenrow}[4]{#1 & \texttt{#2} & \texttt{#3} & \texttt{#4}\\}
\newcommand{\oddrow}[6]{#1 & \texttt{#2} & \texttt{#3} & \texttt{#4} & \texttt{#5} & \texttt{#6}\\}
\newcommand{\certrow}[3]{#2 & \texttt{#3}\\}
\newcommand{\doi}[1]{\href{https://doi.org/#1}{doi:\,#1}}
\begin{document}
\begin{frontmatter}

\title{Total chromatic numbers of line graphs of complete graphs and complete bipartite graphs}

\author[affil1,affil2]{Rongjin Su}
\ead{rongjinsu@outlook.com}

\author[affil1]{Enqiang Zhu\corref{cor1}}
\ead{zeqzeq@e.gzhu.edu.cn}
\cortext[cor1]{Corresponding author}

\affiliation[affil1]{organization={Institute of Computing Science and Technology, Guangzhou University}, city={Guangzhou}, postcode={510555},  country={China}}
\affiliation[affil2]{organization={Cyberspace Institute of Advanced Technology, Guangzhou University}, city={Guangzhou}, postcode={510555},  country={China}}

\begin{abstract}
The line graphs of complete graphs and complete bipartite graphs are known as triangular graphs and rook graphs, respectively. Using cyclic colorings, Hamilton cycle decompositions and holey one-factorizations, we prove that the triangular graph \(L(K_n)\) has total chromatic number \(2n-3\) for every \(n\ge2\), confirming a conjecture of Vignesh et al. For the rook graph, we show that \(L(K_{m,n})\) has total chromatic number \(m+n-1\) except when \((m,n)=(2,2)\) or when the partite sets of \(K_{m,n}\) have odd size \(a\) and even size \(b\) with \(b>(a-1)^2\). In those cases, the total chromatic number is \(m+n\). This result recovers existing results and settles the remaining open case with \(a\ge5\) and \(a<b\le(a-1)^2\). We also show that \(C_4\) is the unique conformable rook graph of Type~II. 
\end{abstract}


\end{frontmatter}

\section{Introduction}
A total coloring of a graph \(G\) is an assignment of colors to \(V(G)\cup E(G)\) such that any two adjacent vertices, any two adjacent edges, and any incident vertex and edge receive distinct colors. The total chromatic number of \(G\), denoted by \(\chi''(G)\), is the minimum number of colors in a total coloring of \(G\). Since a vertex of maximum degree \(\Delta(G)\) and its incident edges must receive pairwise distinct colors, \(\chi''(G)\ge\Delta(G)+1\).
The Total Coloring Conjecture of Behzad and Vizing asserts that \(\Delta(G)+2\) colors suffice for every finite simple graph~\cite{survey,vizing}. A graph is of \emph{Type~I} if \(\chi''(G)=\Delta(G)+1\) and of \emph{Type~II} if \(\chi''(G)=\Delta(G)+2\). Both types occur even among complete graphs. Behzad, Chartrand and Cooper~\cite{bcc} determined that \(K_n\) is of Type~I for odd \(n\) and of Type~II for even \(n\).

For regular graphs, a total coloring attaining the lower bound imposes a parity condition on the vertex color classes. Let \(G\) be a \(d\)-regular graph admitting a total coloring with colors \(1,\ldots,d+1\). For each color \(c\), let \(S_c\) and \(M_c\) be its vertex and edge classes.  At each vertex, the vertex itself and its \(d\) incident edges receive all \(d+1\) colors exactly once. Thus \(M_c\) is a perfect matching of \(G-S_c\), and
\begin{equation}\label{eq:holes}
                  |S_c|+2|M_c|=|V(G)|.
\end{equation}

Following Chetwynd and Hilton~\cite{ch}, a proper \((d+1)\)-vertex coloring of \(G\) is called \emph{conformable} if the size of every color class,
including any empty class, has the same parity as \(|V(G)|\). A conformable vertex coloring with classes \(S_1,\ldots,S_{d+1}\) extends to a \((d+1)\)-total coloring if and only if one can choose a perfect matching \(M_c\) of \(G-S_c\) for each color \(c\) such that these matchings partition \(E(G)\).


The line graph \(L(H)\) of a graph \(H\) has vertex set \(E(H)\), with two distinct vertices adjacent if and only if the corresponding edges (root edges) of \(H\) share an endpoint. For \(H=K_n\), each edge of \(K_n\) shares each of its endpoints with exactly \(n-2\) other edges. Hence the triangular graph \(L(K_n)\) is \((2n-4)\)-regular. Vignesh et al.~\cite{vgs} constructed an optimal total coloring of \(L(K_4)\) and conjectured that \(L(K_n)\) is of Type~I for every \(n\ge2\). Our first result confirms this conjecture.
\begin{theorem}\label{thm:complete}
For every integer \(n\ge2\), the total chromatic number of $L(K_n)$ is $2n-3$, and
\[
                    \chi''(L(K_n))=\Delta(L(K_n))+1=2n-3 .
\]
\end{theorem}

Thatchayani et al.~\cite{tgs25,tgs26} stated that
\(\chi''(L(K_n))=2n-3\) for all odd integers \(n\ge5\). However, gaps remain in their arguments. For \(n\equiv1\pmod4\), the construction in~\cite[Theorem~3.1, pp.~99279--99280]{tgs25}
assigns \(2n-3\) colors to the vertices and edges of \(L(K_n)\), but the proof does not establish that this assignment satisfies the requirements of a proper total coloring. For \(n\equiv3\pmod4\), the last edge formula in \cite[Theorem~3.4, p.~347]{tgs26}, namely
\( 
\varepsilon_{\{\alpha+n-2,\space \alpha+\beta+n-2\}}
\varepsilon_{\{\alpha+\beta+n-2,\space n-2-\alpha\}}
\), 
fails to define an edge of the line graph for certain parameter values. Indeed, setting \(n=7\), \(\alpha=0\), and \(\beta=1\) gives the endpoint indices \(\{5,6\}\) and \(\{6,5\}\). These represent the same edge of \(K_7\), and hence the same vertex of \(L(K_7)\). In this paper, we provide independent constructions for all four residue classes modulo \(4\), including the two odd residue classes.

Alspach~\cite{alspach} proved that \(L(K_n)\) has a one-factorization for \(n\equiv0,1\pmod4\). For \(n\equiv1\pmod4\), Alspach partitions \(E(K_n)\) into \((n-1)/2\) cyclic difference classes and introduces an auxiliary complete graph whose vertices correspond to these classes. He then uses a one-factorization of the auxiliary graph to pair the classes and construct a one-factorization of \(L(K_n)\)~\cite[p.~442]{alspach}. In Proposition~\ref{prop:mid}, we use these cyclic difference classes after assigning midpoint colors to the edges and selected angles of \(K_n\). 
For \(n\equiv2,3\pmod4\), the line graph \(L(K_n)\) has odd order \(\binom n2\) and therefore has no perfect matching. Nevertheless, the matchings required by \eqref{eq:holes} may still exist, since
each \(M_c\) is a perfect matching of \(L(K_n)-S_c\). Faria et al. \cite{fns} proved that \(L(K_n)\) is
conformable and constructed a Type~I total coloring of \(L(K_5)\).

Let \(K_{m,n}\) have partite sets \(\{u_1,\ldots,u_m\}\) and \(\{v_1,\ldots,v_n\}\). Identify the vertex of \(L(K_{m,n})\) corresponding to the edge \(u_iv_j\) with the ordered pair \((i,j)\). Two distinct vertices \((i,j)\) and \((i',j')\) are adjacent if and only if \(i=i'\) or \(j=j'\). Thus \(L(K_{m,n})\cong K_m\square K_n\), the \(m\times n\) rook graph, which is \((m+n-2)\)-regular. This family contains infinitely many graphs of each of Types~I and~II.

\begin{theorem}\label{thm:rook}
Let \(m,n\ge1\). When \(m,n\) have different parities, denote the odd part size by \(a\) and the even part size by \(b\). Then
\[
\chi''(L(K_{m,n}))=
\begin{cases}
m+n,   & (m,n)=(2,2),\\
m+n,   & m,n\text{ have different parities and }b>(a-1)^2,\\
m+n-1, & \text{otherwise}.
\end{cases}
\]
\end{theorem}

The Cartesian-product theorem of Zmazek et al.~\cite[Corollary~1]{zz} establishes the Total Coloring Conjecture for all rook graphs. The types of most rook graphs have already been determined. Castonguay et al.~\cite[p.~6]{cn2026} conjectured that a rook graph is of Type~I if and only if it is conformable. We provide a complete proof of the classification of rook graphs, settling the remaining open cases \(L(K_{a,b})\), where \(a\ge5\) is odd, \(b\) is even, and \(a<b\le(a-1)^2\). As a consequence, we show that \(C_4\) is the unique conformable rook graph of Type~II, thereby disproving this conjecture. Table~\ref{tab:rook-lit} summarizes the previously known cases and the constructions presented in this paper.

\begin{table}[ht]\centering\small
\caption{Parameter ranges for total coloring of rook graphs \(L(K_{m,n})\). In the mixed-parity rows, \(a\) is odd and \(b\) is even.}\label{tab:rook-lit}
\begin{tabular}{@{}lll@{}}
\toprule
Range & Type & Source for the total-coloring classification\\
\midrule
Both sizes odd, or \(b<a\) & I & \cite[Corollary~2]{zz}\\
\((m,n)=(2,2)\) & II & \cite[Example~1]{zz}\\
\((a,b)=(3,4)\) & I & \cite[Example~4]{zz}\\
\(b>(a-1)^2\) & II & \cite[Theorem~3]{kmbgw}\\
\(4\le m\le n\), where \(m\equiv0\pmod2\) and \(n\equiv0,4,6\pmod8\)  & I & \cite[Theorem~2]{kmbgw}\\
\(4\le m< n\), where \(m\equiv0\pmod2\) and \(n\equiv2\pmod8\)  & I & \cite[Theorem~2]{kmbgw}\\
\(a\ge5,\ a<b\le(a-1)^2\) & I & Section~\ref{sec:odd-rook}\\
The other cases & I & Section~\ref{sec:even-rook}\\
\bottomrule
\end{tabular}
\end{table}


\section{Line graphs of complete graphs}\label{sec:complete}
\subsection{Angle partition and coloring}\label{sec:mid}

We identify each vertex of the line graph \(L(H)\) with the corresponding edge of \(H\). For distinct edges \(xy,xz\in E(H)\), denote the edge joining them in \(L(H)\) by \([y,x,z]=[z,x,y]\), and call it an \emph{angle} centered at \(x\). Since \(H\) is simple, the center of each angle is uniquely determined. Coloring the angles of \(H\) thus corresponds to coloring the edges of \(L(H)\).

We use the following two conditions throughout the proofs.
\begin{enumerate}
\item[(V)]\label{crit:vertex}
For every vertex \(x\in V(H)\), the edges of \(H\) incident with \(x\) receive pairwise distinct colors.
\item[(I)]\label{crit:edge}
For every edge \(xy\in E(H)\), the color of \(xy\) and the colors of all angles containing \(xy\), centered at either \(x\) or \(y\), are pairwise distinct.
\end{enumerate}
Condition~(V) ensures that adjacent vertices of \(L(H)\) receive distinct colors. Two distinct edges of \(L(H)\) are adjacent if and only if their corresponding angles share an edge of \(H\). Condition~(I) therefore ensures that adjacent edges of \(L(H)\) receive distinct colors and that each edge has a color different from those of its endpoints. Consequently, conditions~(V) and~(I) are necessary and sufficient for a color assignment to define a proper total coloring of \(L(H)\). When \(L(H)\) is regular and the available color set has size \(\Delta(L(H))+1\), condition~(I) is equivalent to requiring that, for every edge \(xy\in E(H)\), each color occurs exactly once on \(xy\) and the angles containing \(xy\), considered together.

\begin{proposition}\label{prop:mid}
For every integer \(n\ge4\) with \(n\equiv0,1\pmod4\), the triangular graph
\(L(K_n)\) admits a total coloring with \(2n-3\) colors.
\end{proposition}

\begin{proof}
Let \(p=n\) when \(n\) is odd and \(p=n-1\) when \(n\) is even.
Label the vertices of \(K_p\) by \(\Z_p\), and set
\[
D=\{1,\ldots,(p-1)/2\}.
\]
Since every nonzero element of \(\Z_p\) belongs to exactly one of
\(D\) and \(-D\), we obtain an orientation of \(K_p\) by directing
\(xy\) from \(x\) to \(y\) if \(y-x\in D\).
As \(p\) is odd, the midpoint
\[
\mu(x,y)=\frac{x+y}{2}
\]
is well defined in \(\Z_p\).
Take colors \(A_i\), indexed by \(i\in\Z_p\), and assign color \(A_{\mu(x,y)}\) to each edge \(xy\) of \(K_p\). For each fixed \(x\in\Z_p\), the map \(y\mapsto\mu(x,y)\) is injective on \(\Z_p\setminus\{x\}\), so condition~(V) holds at every vertex of \(K_p\). Assign color \(A_{\mu(y,z)}\) to the angle \([y,x,z]\) whenever one of \(xy,xz\) enters \(x\) and the other leaves \(x\).
Leave all other angles uncolored.

We first verify condition~(I) for this partial coloring. Fix an oriented edge \(x\to y\), and write \(a=\mu(x,y)\). The colored angles containing \(xy\) and centered at \(x\) involve the edges \(z\to x\). Their color indices are 
\[
\mu(y,z)=a+\frac{z-x}{2},
\qquad z-x\in-D.
\]
Similarly, the colored angles containing \(xy\) and centered at \(y\) involve the edges \(y\to w\), and their color indices are
\[
\mu(x,w)=a+\frac{w-y}{2},
\qquad w-y\in D.
\]
Since \(D\cup(-D)=\Z_p\setminus\{0\}\) and the map
\(t\mapsto a+t/2\) is a bijection of \(\Z_p\), these two lists together contain every residue other than \(a\) exactly once. Together with the color \(A_a\) of \(xy\), the assigned colors therefore include every \(A_i\) exactly once.

If \(n=p+1\), adjoin a vertex \(\infty\) to obtain \(K_n\). Assign color \(A_x\) to \(\infty x\) and color \(A_{\mu(x,y)}\) to \([x,\infty,y]\). Condition~(V) holds at \(\infty\), since the colors \(A_x\) are distinct. It also holds at each finite vertex \(x\), since \(\mu(x,y)=x\) would imply \(y=x\). For a fixed edge \(\infty x\), the values \(\mu(x,y)\), with \(y\ne x\), run through all residues other than \(x\) exactly once. Thus the color of \(\infty x\), together with the colors of the angles containing it and centered at \(\infty\), includes every \(A_i\) exactly once. Angles centered at a finite vertex and containing an edge to \(\infty\) remain uncolored.

We now color the remaining angles. Partition \(E(K_p)\) into the cyclic difference classes
\[
B_d=\{x(x+d):x\in\Z_p\},
\qquad d\in D.
\]
When \(n\) is even, include the additional class
\[
B_*=\{\infty x:x\in\Z_p\}.
\]
At each finite vertex, every class \(B_d\) contains exactly one incoming edge and one outgoing edge, and the angle between them has already been colored. All angles between edges of \(B_*\) have also been colored. Hence every uncolored angle joins edges from two distinct classes.

Fix distinct \(d,e\in D\), and consider an edge \(x\to y\) in \(B_d\). Exactly two uncolored angles containing this edge involve edges of \(B_e\): one uses the outgoing \(e\)-edge at \(x\), and the other uses the incoming \(e\)-edge at \(y\). These two \(e\)-edges are distinct, since an edge incident with both \(x\) and \(y\) would have to be \(xy\). Interchanging \(d\) and \(e\) gives the same degree count for each edge in \(B_e\). In the even case, every edge in \(B_d\) forms an uncolored angle with the star edge at each of its endpoints. Conversely, each star edge forms uncolored angles with the incoming and outgoing \(d\)-edges at its finite endpoint. Thus, for any two distinct classes, the uncolored edges of \(L(K_n)\) between them form a spanning \(2\)-regular bipartite graph. Each component is an even cycle and decomposes into two perfect matchings. Taking the corresponding unions over all components gives two perfect matchings between the two classes.

The number of classes is
\[
h=
\begin{cases}
(n-1)/2, & \text{if \(n\) is odd},\\
n/2, & \text{if \(n\) is even}.
\end{cases}
\]
Our assumption on \(n\) implies that \(h\) is even. Use a one-factorization of the complete graph \(K_h\) on these classes to organize their pairings. For completeness, when \(h\ge4\), label the classes by \(\{*\}\cup\Z_{h-1}\) and define
\[
F_a=
\bigl\{\{*,a\}\bigr\}
\cup
\bigl\{\{a-j,a+j\}:1\le j\le(h-2)/2\bigr\},
\qquad a\in\Z_{h-1},
\]
with arithmetic in \(\Z_{h-1}\). Each \(F_a\) is a perfect matching. Every pair of distinct residues occurs in the factor indexed by its midpoint, and each pair containing \(*\) occurs exactly once. Thus the \(F_a\) form a one-factorization of \(K_h\). For \(h=2\), use the unique factor consisting of the single pair.

Assign two distinct new colors to each factor, using colors disjoint from \(\{A_i:i\in\Z_p\}\) and from those assigned to other factors. For every pair of classes in a factor, color its two bipartite perfect matchings with the two colors assigned to that factor. Since each factor pairs every class exactly once, each vertex of \(L(K_n)\) is incident with exactly one edge of each of its two colors. Moreover, each pair of classes occurs in exactly one factor, so every previously uncolored angle receives exactly one color.

At each edge of \(K_n\), its own color and the colors of the angles containing it now include every \(A_i\) and every new color exactly once. Hence conditions~(V) and~(I) hold, giving a proper total coloring of \(L(K_n)\). The number of colors is
\[
p+2(h-1)=
\begin{cases}
n+(n-3)=2n-3, & \text{if \(n\) is odd},\\
(n-1)+(n-2)=2n-3, & \text{if \(n\) is even}.
\end{cases}
\]
\end{proof}

\subsection{Hamiltonian decompositions and holey one-factorizations}
\label{sec:frame}

To construct a total coloring of \(L(K_n)\) with \(2n-3\) colors for \(n\equiv2,3\pmod4\), we use two classical decompositions, namely the Walecki Hamiltonian decomposition and a holey one-factorization.

\subsubsection*{The Walecki Hamiltonian decomposition}

Let \(m=2k+1\), where \(k\ge1\), and label the vertices of \(K_m\) by \(\{x_*\}\cup\Z_{2k}\).
For \(0\le i<k\), define \(F_i\) by the cyclic order~\cite{walecki} 
\begin{equation}\label{eq:walecki}
(x_*,\,i,\,i-1,\,i+1,\,i-2,\,i+2,\,\ldots,\,
 i-(k-1),\,i+(k-1),\,i-k,\,x_*).
\end{equation}
All finite labels are taken modulo \(2k\). The intermediate entries are the pairs \(i-h,i+h\), taken in increasing order of \(h=1,\ldots,k-1\). In particular, when \(k=1\), the cycle is \((x_*,0,1,x_*)\). The offsets \(-k,-k+1,\ldots,k-1\) occur exactly once, so each \(F_i\) is a Hamiltonian cycle. These cycles \(F_0,F_1,\ldots,F_{k-1}\) partition \(E(K_m)\) and thus form a Hamiltonian decomposition of \(K_m\).

\subsubsection*{Holey one-factorization}

Let \(K_{2,2,\ldots,2}\) be the complete \(k\)-partite graph with groups \(V_1,\ldots,V_k\), each of size two. A \emph{holey one-factorization of type \(2^k\)} is a partition of its edge set into matchings, each of which leaves exactly one group uncovered and covers every vertex in the remaining groups. Such a factorization exists for every \(k\ge3\), by the Rees-Stinson Theorem~\cite[Theorem~1.4]{rs} (see also~\cite[Theorem~3.1]{dg}).

In any such factorization, exactly two matchings miss each group. Indeed, let \(t\) be the total number of matchings, and let \(b_i\) be the number that miss \(V_i\). Each vertex of \(V_i\) is covered by exactly \(t-b_i\) matchings. Since these matchings partition the edge set and each vertex
has degree \(2(k-1)\), we obtain
\[
t-b_i=2(k-1),\qquad 1\le i\le k.
\]
Thus, \(b_1=\cdots=b_k=b\).
Each matching misses exactly one group, so
\(t=\sum_{i=1}^{k}b_i=kb\), and hence \(b=2\).

\subsection{Layer structure and color extension}\label{sec:pairs}

Partition the vertices of \(K_{4k+2}\) into \(m=2k+1\) pairs \(\{x^0,x^1\}\), indexed by the vertices of \(K_m\), and write \(d_x=x^0x^1\).
Each edge \(xy\) of the index graph \(K_m\) represents the four
edges
\[
x^sy^t,\qquad s,t\in\{0,1\},
\]
which we call \emph{links}. The links, together with the paired
edges \(d_x\), partition \(E(K_{4k+2})\).

Apply the Walecki decomposition~\eqref{eq:walecki} to the index
graph. For \(0\le i<k\), the links above the edges of \(F_i\)
form \emph{layer \(i\)}.
The paired edges \(d_x\) form a matching. Every angle involving
a paired edge and a link can be colored within the layer
containing that link. The angles between links in distinct layers
are described by the following lemma.

\begin{lemma}\label{lem:four}
For \(0\le i<k\) and \(a\in\{0,1\}\), let \(X_{i,a}\) consist
of the links \(x^sy^t\) in layer \(i\) with
\(s+t\equiv a\pmod2\).
For \(i\ne j\) and \(a,b\in\{0,1\}\), the angles between
\(X_{i,a}\) and \(X_{j,b}\) form a spanning four-regular
bipartite graph with these two classes as its parts.
This graph decomposes into four perfect matchings determined
by cyclic orientations of \(F_i\) and \(F_j\).
\end{lemma}

\begin{proof}
Fix a link \(e=x^sy^t\in X_{i,a}\).
At \(x^s\), each of the two neighbors \(w\) of \(x\) in \(F_j\)
gives exactly one link in \(X_{j,b}\), since precisely one of
\(x^sw^0,x^sw^1\) has superscript sum congruent to \(b\) modulo
two. These links give two angles containing \(e\).
The same argument at \(y^t\) gives two further angles.
A link counted at both endpoints would have to lie above the
index edge \(xy\), which belongs to \(F_i\) and cannot belong
to \(F_j\). Thus every vertex in \(X_{i,a}\) has degree four.
Interchanging \(i\) and \(j\) proves the same assertion for
\(X_{j,b}\).

To specify the four perfect matchings, orient \(F_i\) and \(F_j\)
cyclically and direct each link according to its index edge.
Label each angle between the two classes by
\((\epsilon,\delta)\in\{0,1\}^2\), where its common endpoint
is the tail or head of its \(i\)-link according as
\(\epsilon=0\) or \(1\), and the tail or head of its \(j\)-link
according as \(\delta=0\) or \(1\).

For a fixed \(i\)-link, \(\epsilon\) selects its endpoint.
At that endpoint, \(\delta\) selects one of the two neighbors
in \(F_j\), and the parity condition defining \(X_{j,b}\)
determines the superscript of the other endpoint.
Thus exactly one incident angle has any prescribed label
\((\epsilon,\delta)\). The symmetric argument applies to each
\(j\)-link. Consequently, each of the four labels defines a
perfect matching.
\end{proof}

The preceding lemma supplies the bipartite graphs required by
the following extension lemma. The holey one-factorization
organizes their perfect matchings so that each vertex receives
all colors assigned to the other layers.

\begin{lemma}\label{lem:lift}
Let \(G\) have a proper partial total coloring in which every
vertex is colored. Let
\[
X_{i,a}\subseteq V(G),
\qquad 0\le i<k,\quad a\in\{0,1\},
\]
be pairwise disjoint vertex classes, where \(k\ge3\).
Suppose every uncolored edge joins classes with different first
indices and, for every \(i\ne j\) and \(a,b\in\{0,1\}\), the
uncolored edges between \(X_{i,a}\) and \(X_{j,b}\) form a
spanning four-regular bipartite graph.

Let \(P_0,\ldots,P_{k-1}\) be pairwise disjoint sets of eight
colors each. Suppose that, at every vertex of \(X_{i,a}\),
the vertex color and the colors of its already colored incident
edges avoid every \(P_j\) with \(j\ne i\).
Then the coloring extends to a proper total coloring.
At each vertex of \(X_{i,a}\), every color in every \(P_j\)
with \(j\ne i\) occurs exactly once on the newly colored edges.
\end{lemma}

\begin{proof}
Represent each class \(X_{i,a}\) by the auxiliary vertex
\((i,a)\), and take a holey one-factorization of the complete
multipartite graph with groups
\[
\{(i,0),(i,1)\},\qquad 0\le i<k.
\]
For each \(j\), partition \(P_j\) into two four-element sets
and assign these sets to the two auxiliary matchings omitting
group \(j\).

Each auxiliary edge corresponds to a four-regular bipartite
graph formed by the uncolored edges between its two vertex
classes. This graph decomposes into four perfect matchings.
Indeed, its two parts have equal size by counting edges.
For any subset \(S\) of one part, counting the edges incident
with \(S\) gives
\[
4|S|\le4|N(S)|.
\]
Hall's theorem therefore yields a perfect matching.
Removing it leaves a three-regular bipartite graph, and repeating
the same argument gives the required decomposition.
Color these four perfect matchings with the four colors assigned
to the unique auxiliary matching containing the auxiliary edge.

Every uncolored edge corresponds to exactly one auxiliary edge
and consequently receives exactly one color.
Fix a vertex in \(X_{i,a}\).
For each \(j\ne i\), every auxiliary matching omitting group \(j\)
contains exactly one edge incident with \((i,a)\).
The corresponding bipartite graph supplies each of its four
assigned colors exactly once at the chosen vertex.
The two auxiliary matchings omitting group \(j\) therefore
supply every color of \(P_j\) exactly once.
The auxiliary matchings omitting group \(i\) contribute no
edge incident with \((i,a)\).

Thus the newly colored edges at each vertex have pairwise
distinct colors. By hypothesis, their colors also differ from
the vertex color and from the colors of all previously colored
incident edges. Hence the completed assignment is a proper
total coloring with the stated property.
\end{proof}

To apply Lemma~\ref{lem:lift}, we first need a total coloring
within each layer together with the paired edges.
All paired edges will receive a common color \(0\), while
layer \(i\) will use an additional set \(P_i\) of eight colors,
with these sets chosen pairwise disjoint.
We therefore turn to a nine-color construction on a single cycle.

\subsubsection*{A coloring on one cycle}

The graph formed by the links above a cycle of length \(m\),
together with its paired edges, is \(C_m[K_2]\).
Here each cycle vertex is replaced by two adjacent vertices,
and consecutive pairs are joined by all four links.
This graph is five-regular, so its line graph is eight-regular.

Call each pair \(\{x^0,x^1\}\) a \emph{column}.
For three consecutive columns \(y,x,z\) in the cyclic order,
list the five neighbors of \(x^s\) as
\begin{equation}\label{eq:slots}
x^{1-s},\quad y^0,\quad y^1,\quad z^0,\quad z^1.
\end{equation}
Number these positions from zero to four.

Each row of Table~\ref{tab:nine} specifies a local color
assignment at column \(x\), with entries indexed from zero.
The entry \(u[2s+t]\) gives the color of the vertex of the
line graph corresponding to the forward link \(x^sz^t\).
The ten entries of \(w_s\) give the colors of the angles
centered at \(x^s\), in lexicographic order of pairs of positions
in~\eqref{eq:slots}.
In particular, the first four entries correspond to
\[
(0,1),\quad(0,2),\quad(0,3),\quad(0,4),
\]
which are precisely the angles centered at \(x^s\) and containing
\(d_x\).

\begin{table}[ht]
\centering
\small
\caption{Local color assignments on \(C_m[K_2]\) using colors
\(\{0,\ldots,8\}\). Every paired edge \(d_x\) has color \(0\).}
\label{tab:nine}
\begin{tabular}{@{}cccc@{}}
\toprule
Row & \(u\) & \(w_0\) & \(w_1\)\\
\midrule
\evenrow{A}{1267}{6534823768}{7812624758}
\evenrow{B}{2581}{4568056437}{1327075164}
\evenrow{C}{4132}{3675018530}{2841014230}
\evenrow{D}{2134}{3814682576}{6527742865}
\evenrow{E}{4132}{4678703105}{5321803104}
\bottomrule
\end{tabular}
\end{table}

\begin{lemma}\label{lem:ring}
For every \(m\ge3\), \(L(C_m[K_2])\) admits a nine-color total coloring in which all paired edges \(d_x\) have vertex color \(0\) and all links have vertex colors in \(\{1,\ldots,8\}\).
\end{lemma}
\begin{proof}
Choose the rows cyclically in the order
\[
 \begin{cases}
 \word{ABC}(\word{DE})^{(m-3)/2},&m\text{ odd},\\
 (\word{DE})^{m/2},&m\text{ even}.
 \end{cases}
\]
The final row is followed by the first. When \(m=3\) the closing pair is \(\word{CA}\). Longer odd cycles close with \(\word{EA}\), and even cycles use only \(\word{DE}\) and \(\word{ED}\). Hence it suffices to check the five rows and the seven ordered pairs
\[
             \word{AB},\ \word{BC},\ \word{CA},\ \word{CD},\
             \word{DE},\ \word{ED},\ \word{EA}.
\]

Write \(\uplus\) for multiset union, which adds the multiplicities of each color. For a row \(R\), let \(W_{R,s}(j)\) be the multiset of entries of \(w_s\) indexed by position pairs containing \(j\). Let \(\Gamma_q\) be the multiset containing each color \(0,\ldots,q-1\) once. Equality with \(\Gamma_q\) therefore checks both coverage and distinctness. At \(d_x\), test (I) counts its color and the four angles at each endpoint. The five rows give
\begin{equation}\label{eq:dcheck}
                \{0\}\uplus W_{R,0}(0)\uplus W_{R,1}(0)=\Gamma_9 .
\end{equation}
For instance in row \(\word A\) the two four-entry lists are \(6,5,3,4\) and \(7,8,1,2\).

For a link from superscript \(s\) of row \(R\) to superscript \(t\) of row \(S\), the far endpoint is at position \(3+t\) in the first column and the near endpoint at position \(1+s\) in the second. Thus the two ends contribute the two multisets in
\begin{equation}\label{eq:linkcheck}
       \{u_R[2s+t]\}\uplus W_{R,s}(3+t)\uplus W_{S,t}(1+s)=\Gamma_9 .
\end{equation}
At \(\word{AB}\) with \(s=t=0\), the three lists are \(1\), then \(3,2,7,8\), then \(4,0,5,6\). Test (V) at the root vertex with superscript \(t\) in row \(S\) reads
\begin{equation}\label{eq:rootcheck}
             0,\quad u_R[t],\quad u_R[2+t],\quad u_S[2t],\quad u_S[2t+1]
             \quad\text{are distinct}.
\end{equation}
The middle two entries are the backward link colors and the last two are the forward link colors. Substituting the seven ordered row pairs gives each color exactly once in the \(7\cdot4\) instances of \eqref{eq:linkcheck}, and gives five distinct colors in the \(7\cdot2\) instances of \eqref{eq:rootcheck}. Each \(u\)-word uses only \(1,\ldots,8\). Every angle has been assigned at its center. Equations \eqref{eq:dcheck} and \eqref{eq:linkcheck} establish (I), and \eqref{eq:rootcheck} establishes (V).
\end{proof}

\begin{proposition}\label{prop:fourtwo}
For \(k=1\) and for every \(k\ge3\), \(L(K_{4k+2})\) has a total coloring with \(8k+1\) colors.
\end{proposition}
\begin{proof}
Use a common color \(0\) and disjoint private color sets \(P_i\) of eight colors for the \(k\) Hamilton cycles of \(K_{2k+1}\). In layer \(i\) apply Lemma~\ref{lem:ring}, relabeling its eight nonzero colors by \(P_i\). Every copy of \(d_x\) has color \(0\), so the layers agree on their common vertices. An angle containing \(d_x\) is colored only in the layer of its other root edge.

At \(d_x\) the eight incident angles from layer \(i\) use \(P_i\) exactly once, by \eqref{eq:dcheck}. Taken over the layers, these angles and the vertex use all \(8k+1\) colors. At a link of layer \(i\), the link itself and its colored angles use exactly \(\{0\}\cup P_i\), by \eqref{eq:linkcheck}. At every root vertex the incident links of one layer have different colors by \eqref{eq:rootcheck}, links of different layers have disjoint color sets, and the paired edge has color \(0\). Thus the partial coloring is proper.

If \(k=1\), every angle is already colored. If \(k\ge3\), only angles between links from different layers remain. Lemma~\ref{lem:four} gives the four-regular bipartite graphs required by Lemma~\ref{lem:lift}. Applying the latter lemma places every \(P_j\), \(j\ne i\), once at a link of layer \(i\). This completes test (I) there, with a total of \(8k+1=2(4k+2)-3\) colors.
\end{proof}

For example, when \(k=3\) one can see all the auxiliary matchings explicitly. Number the layers modulo 3. For each omitted layer \(i\) and each \(t\in\{0,1\}\), pair \((i+1,a)\) with \((i+2,a+t\bmod2)\) for \(a=0,1\). Every edge between the two surviving layers occurs for exactly one value of \(t\). Divide \(P_i\) into two sets of four colors and use the set indexed by \(t\) on the four oriented matchings of Lemma~\ref{lem:four} for each paired class. A link in either surviving layer receives all eight colors of \(P_i\).

\subsection{The unpaired vertex at orders three modulo four}\label{sec:apex}
Suppose \(n=4k+3\), \(m=2k+1\), and \(k\ge3\). Begin with the paired realization of \(K_{4k+2}\) from Section~\ref{sec:pairs} and adjoin one vertex \(\omega\) adjacent to every other vertex. Put \(p_x^s=\omega x^s\). The \(2m\) vertices \(p_x^s\) in the line graph form a clique since any two of their root edges meet at \(\omega\). We must assign them \(2m\) distinct vertex colors, while respecting the angles at the opposite ends of those edges.

\subsubsection*{Choosing the layers and the columns}
Use the Hamilton cycles \(F_0,\ldots,F_{k-1}\) of \(K_m\) from \eqref{eq:walecki}, directed in the displayed order.

In layer \(i\), mark the two neighbors \(i-k,i\) of \(x_*\), in predecessor and successor order. These pairs partition the finite labels. In the unique layer marking a column \(x\ne x_*\), we will choose the final colors of \(p_x^0,p_x^1\). Take a common color set \(B=\{0,1,2\}\) and an eight-element color set \(P_i\) for each layer \(i\), with all these sets pairwise disjoint.

At an ordinary root vertex \(x^s\) use the six neighbor positions
\begin{equation}\label{eq:six}
                 x^{1-s},\quad y^0,\quad y^1,\quad z^0,\quad z^1,\quad \omega ,
\end{equation}
where \(y,z\) precede and follow \(x\) on \(F_i\). Layer \(i\) colors every angle formed there by two of these six edges. At \(\omega\) the same layer colors the angle between \(p_x^0,p_x^1\) in each column and the four angles between \(p_x^s,p_z^t\) in successive columns. In particular all angles at \(\omega\) between different columns belong to one layer, since the edge between those columns belongs to a unique Hamilton cycle.

There is a small overlap. The vertices \(d_x,p_x^0,p_x^1\) form a triangle \(T_x\) of the line graph. Its two edges \(d_xp_x^s\) have ordinary centers and its edge \(p_x^0p_x^1\) has center \(\omega\). All three appear in every layer. To see that these are the only repeated angles, observe that an ordinary angle involving a link identifies its layer, and the preceding count deals with all angles at \(\omega\). Ordinary angles between links of different layers are precisely the angles left for Lemma~\ref{lem:lift}.

\subsubsection*{An eleven-color local assignment}
Use local colors \(0,\ldots,10\), identifying \(3,\ldots,10\) bijectively with \(P_i\). The symbol \texttt{A} in a word means 10. Give every \(d_x\) and every edge \(p_x^0p_x^1\) color 0. Around the cycle use the rows of Table~\ref{tab:eleven} in the order
\[
                      \word{ABCDE}(\word{FG})^{(m-5)/2}.
\]
Place \(x_*\) at row \(\word C\), assign its predecessor \(i-k\) to row \(\word B\) and its successor \(i\) to row \(\word D\), and continue in the cyclic order. For instance in \(F_0\) of \(K_7\), the columns \((x_*,0,5,1,4,2,3)\) receive \(\word{CDEFGAB}\), so columns \(3,0\) are marked. As before \(u\) gives the four forward link colors and \(w_s\) gives the angle colors at \(x^s\), now for the fifteen position pairs in \eqref{eq:six}. There are two extra words. The two digits of \(\ell\) give temporary labels of \(p_x^0,p_x^1\) for use within this layer. The four digits \(h[2s+t]\) give the angle colors at \(\omega\) for \(p_x^s,p_z^t\). These angles, like all the other angle colors, keep their assigned colors when the layers are joined.
\begin{table}[ht]\centering\small
\caption{Local data for the layer containing the universal vertex. Columns \(\word B\) and \(\word D\) carry the four private labels.}\label{tab:eleven}
\begin{tabular}{@{}cccccc@{}}\toprule
Row & \(\ell\) & \(u\) & \(w_0\) & \(w_1\) & \(h\)\\\midrule
\oddrow{A}{12}{9563}{967A25024A19458}{385415A97916038}{A64A}
\oddrow{B}{34}{4A97}{647822831178965}{9A3516037725428}{9739}
\oddrow{C}{12}{7568}{368A2A205518946}{49751021616A934}{7A85}
\oddrow{D}{56}{9374}{A83920163A54261}{4765123870A3192}{A948}
\oddrow{E}{12}{A88A}{5A6424708825136}{89371740A036274}{7935}
\oddrow{F}{12}{5665}{496525209A16348}{387A15A97916034}{5AA8}
\oddrow{G}{12}{A88A}{956421708824136}{A87317249326047}{7935}
\bottomrule\end{tabular}
\end{table}
Use the same definition of \(W_{R,s}(j)\) with the six positions in \eqref{eq:six}. Each row satisfies \eqref{eq:dcheck} with \(\Gamma_{11}\) in place of \(\Gamma_9\). The words \(w_0,w_1\) assign \(2,1\), respectively, to the position pair \((0,5)\). Every layer therefore assigns the same colors \(2,1,0\) to \(d_xp_x^0,d_xp_x^1,p_x^0p_x^1\), respectively. Each \(u\)-word uses only private colors.

Across all the cycle lengths \(m=2k+1\) in this construction, the possible ordered consecutive row pairs are
\[
 \word{AB},\ \word{BC},\ \word{CD},\ \word{DE},\
 \word{EF},\ \word{FG},\ \word{GF},\ \word{GA}.
\]
The last row is followed by the first. At \(m=7\), the word has only one \(\word{FG}\) block and \(\word{GF}\) first occurs at \(m=9\). For each such pair \(R,S\), \eqref{eq:linkcheck}, with \(\Gamma_{11}\) on its right-hand side, checks the color of each of the four links and its ten incident angles. Appending \(\ell_S[t]\) to the five entries in \eqref{eq:rootcheck} checks the six vertex colors on the root edges at superscript \(t\) of \(S\).

There is one further test, at a clique vertex \(p_x^t\) in column \(S\). Its five ordinary angles are the entries \(W_{S,t}(5)\). At \(\omega\) it meets the other edge of its own column (color \(0\)), two edges from the preceding column (entries \(h_R[t],h_R[2+t]\)), and two from the following column (entries \(h_S[2t],h_S[2t+1]\)). Thus, writing braces for a multiset in the left side below, the test is
\begin{equation}\label{eq:spoke}
 \{\ell_S[t],\,0,\,h_R[t],\,h_R[2+t],\,h_S[2t],\,h_S[2t+1]\}
            \uplus W_{S,t}(5)=\Gamma_{11} .
\end{equation}
For example, at \(\word{AB}\) and \(t=0\) the label is 3, the five colors at \(\omega\) are \(0,10,4,9,7\), and the five ordinary colors are \(2,1,8,6,5\). This uses every color exactly once. For the same ordered row pair the \(00\)-link has color \(9\), with angle lists \(7,0,10,4,5\) and \(6,2,8,3,1\). Substitution verifies \eqref{eq:linkcheck} for all \(8\cdot4\) link choices and \eqref{eq:spoke} for all \(8\cdot2\) choices of clique vertex. In each of the \(8\cdot2\) tests at an ordinary root vertex, the six entries are distinct. These identities concern a single row or two consecutive rows, so their verification applies to every cycle length in this construction. 

\subsubsection*{Passing from local labels to vertex colors}
Put \(\lambda_s=1+s\). At \(x_*\), color \(p_{x_*}^s\) by \(\lambda_s\). At a column \(x\ne x_*\), give \(p_x^s\) the private color represented by its label in the unique layer marking \(x\). In each layer the four labels chosen this way are \(3,4\) at \(\word B\) and \(5,6\) at \(\word D\). They are distinct. Different layers use disjoint private color sets, and \(\lambda_0,\lambda_1\) are common colors. We have therefore assigned \(4k+2=2m\) distinct colors to the clique at \(\omega\).

For a clique vertex \(p_x^s\), Table~\ref{tab:apex-incidences} gives the colors contributed by the overlapping triangle, the individual layers, and the final vertex. In an unmarked layer, deleting the local label \(\lambda_s\) and the two triangle colors from \eqref{eq:spoke} leaves precisely \(P_i\). In the marked layer \(j\), its local label is \(c\in P_j\), so the same deletion with \(c\) leaves \((P_j\setminus\{c\})\cup\{\lambda_s\}\). Each triangle incidence occurs once in the assembled graph. The displayed sets, with the final vertex color treated as a singleton, partition \(B\cup\bigcup_iP_i\), proving (I) both at marked columns and at \(x_*\).

\begin{table}[ht]\centering\small
\caption{Vertex color and incident edge colors at \(p_x^s\). When \(x\ne x_*\), \(j\) is its marked layer and \(c\in P_j\) is its final vertex color.}\label{tab:apex-incidences}
\begin{tabular}{@{}lll@{}}
\toprule
Source & \(x=x_*\) & \(x\ne x_*\)\\
\midrule
Two incidences in \(T_x\) & \(B\setminus\{\lambda_s\}\) & \(B\setminus\{\lambda_s\}\)\\
Eight other incidences per unmarked layer \(i\) & \(P_i\) & \(P_i\)\\
Eight other incidences in the marked layer & & \((P_j\setminus\{c\})\cup\{\lambda_s\}\)\\
Vertex color & \(\lambda_s\) & \(c\)\\
\bottomrule
\end{tabular}
\end{table}

At \(d_x\), its own color and the two edges to \(p_x^0,p_x^1\) give \(0,2,1\). By \eqref{eq:dcheck} each layer supplies exactly its eight private colors on the remaining incidences, proving (I) there. For (V) at an ordinary \(x^s\), its incident links have different colors within each layer by \eqref{eq:rootcheck}, and across layers because their color sets are disjoint. The edge \(d_x\) uses \(0\). If \(p_x^s\) has a private color, that color can coincide with a link color only in the marked layer, where the six-entry test already excludes the coincidence. At \(x_*\), the two clique colors are common and all link colors are private. Together with the clique check at \(\omega\), this proves (V) throughout.

Finally, a link in layer \(i\) still sees \(B\cup P_i\) among its own color and its colored incidences. Its vertex color and all its angle colors are unchanged. Lemma~\ref{lem:four} and Lemma~\ref{lem:lift} apply to exactly the remaining cross-layer angles and supply all \(P_j\) for \(j\ne i\). Thus (I) holds at the links as well. We have obtained a total coloring with \(3+8k=2n-3\) colors.

\subsection{The remaining orders and completion of the proof}\label{sec:small}
It remains to check which orders the constructions cover. For \(n=2\), the line graph has one isolated vertex. For \(n=3\), it is a triangle. Color the three vertices differently and give each edge the color of the opposite vertex. For \(n\ge4\) the following cases account for all but three orders.
\begin{itemize}
\item If \(n\equiv0,1\pmod4\), use Proposition~\ref{prop:mid}.
\item At orders \(4k+2\) with \(k\ge1\), Proposition~\ref{prop:fourtwo} applies unless \(k=2\), leaving only \(n=10\).
\item If \(n=4k+3\) and \(k\ge3\), use Section~\ref{sec:apex}. The values with \(k=1,2\) are \(7,11\).
\end{itemize}

Tables~\ref{tab:small-seven}, \ref{tab:small-ten} and \ref{tab:small-eleven} in \ref{app:verification} give the remaining three colorings. Number the root vertices \(0,\ldots,n-1\) and use the first \(2n-3\) symbols of \texttt{0123456789ABCDEFGHI} as the color set. Read row \(V\) in lexicographic order of the pairs \(x<y\) to obtain the vertex colors \(v_{xy}=v_{yx}\). For row \(x\), read the pairs \(y<z\) with \(x\notin\{y,z\}\) in lexicographic order to obtain the angle colors \(a_x(y,z)=a_x(z,y)\).

For (V), the \(n-1\) values \(v_{xy}\) with \(y\ne x\) are distinct for each \(x\). For (I), collect the following entries at each root edge \(xy\):
\begin{equation}\label{eq:cert}
 (v_{xy}),\qquad (a_x(y,z):z\notin\{x,y\}),\qquad
                         (a_y(x,z):z\notin\{x,y\}).
\end{equation}
The \(1+2(n-2)=2n-3\) entries contain each color exactly once. For instance, at \(n=7\) and \(xy=01\), the three lists are encoded by \texttt{2}, \texttt{3A469} and \texttt{75081}. The verifier described in \ref{app:verification} checks all entries for both tests. Thus the three assignments and the preceding constructions give total colorings with \(2n-3=\Delta(L(K_n))+1\) colors, proving Theorem~\ref{thm:complete}.

\section{Line graphs of complete bipartite graphs}\label{sec:rook}
Write \(R_{r,s}=K_r\square K_s\), with \(r\) rows and \(s\) columns. A horizontal edge joins two cells in a row, and a vertical edge joins two cells in a column. Transposing the array interchanges \(r\) and \(s\). Put \(q=r+s-1\). At a cell the vertex, its \(s-1\) horizontal edges and its \(r-1\) vertical edges require \(q\) distinct colors.

\subsection{An odd number of rows}\label{sec:odd-rook}
Assume that \(r\) is odd. First suppose that \(s\) is even and that a \(q\)-total coloring exists. By \eqref{eq:holes} each vertex color class has even size, since \(rs\) is even. It also meets each row in at most one cell, because a row is a clique. As \(r\) is odd, each class therefore has at most \(r-1\) cells. Summing over the \(q\) colors gives
\begin{equation}\label{eq:threshold}
              rs\le (r+s-1)(r-1)
              \quad\Longleftrightarrow\quad s\le(r-1)^2.
\end{equation}
We now construct a coloring with \(q\) colors whenever \(s\) is odd or \(s\) is even and satisfies \eqref{eq:threshold}.

\subsubsection*{Balancing the horizontal color classes}
Label the columns \(0,\ldots,s-1\), and use \(\Z_q\) as the color set. We need a proper edge coloring of one \(K_s\) whose color classes differ in size by at most one. To obtain it, first give the edge \(xy\) color \(x+y\pmod q\). At vertex \(x\), distinct neighbors have distinct residues because \(s\le q\), so the coloring is proper. Let \(e_c\) be the number of edges of color \(c\), counting unused colors as classes of size zero.

If \(e_c\ge e_d+2\), consider the graph formed by the edges of colors \(c,d\). Each component containing an edge is an alternating path or an even cycle. A cycle has equally many edges of the two colors. The excess of \(c\)-edges on any path is \(0,1\), or \(-1\), so some path has one more \(c\)-edge than \(d\)-edge. Interchange these two colors along the entire path. Properness is preserved because any incident edge of either color belongs to the same component. The class sizes become \(e_c-1,e_d+1\), decreasing \(\sum_c e_c^2\) by \(2(e_c-e_d-1)>0\). Repetition terminates with all sizes differing by at most one. Copy this edge coloring to every row.

At column \(j\), let \(P_j\) be the colors missing from the \(s-1\) horizontal incidences at a cell of that column. All the rows have the same horizontal coloring, so \(P_j\) is well defined and \(|P_j|=q-(s-1)=r\). For color \(c\), put \(h_c=|\{j:c\in P_j\}|\). The edges of color \(c\) in one row form a matching, so precisely \(2e_c\) columns are incident with them. It follows that
\begin{equation}\label{eq:missing}
     h_c=s-2e_c,\qquad \sum_{c\in\Z_q}h_c=rs,\qquad
     \max_c h_c-\min_c h_c\le 2.
\end{equation}
All \(h_c\) have the parity of \(s\). In particular, if their average is at most an integer \(t\) of that parity, their maximum is at most \(t\). Indeed, a maximum of at least \(t+2\) would force every other value to be at least \(t\), and the average would exceed \(t\).

For odd \(s\), the average \(rs/q\) is at most \(r\) because \(q\ge s\), and \(r\) is odd. Thus \(h_c\le r\). For even \(s\le(r-1)^2\), inequality \eqref{eq:threshold} gives \(rs/q\le r-1\), now an even integer bound. Thus \(h_c\le r-1\). In either case each color belongs to at most \(r\) of the sets \(P_j\).

\subsubsection*{Distributing the missing colors}
Form a bipartite graph with the \(s\) column labels on one side and the colors in \(\Z_q\) on the other. Join \(j\) to \(c\) exactly when \(c\in P_j\). Every column has degree \(r\), and the degree of \(c\) is \(h_c\le r\). Its edges split into \(r\) matchings as follows. Add \(q-s\) dummy vertices to the column side. The sum of the deficits from degree \(r\) is the same on the two sides, since they now have the same size and degree sum. Join deficient vertices on opposite sides until all deficits vanish, allowing parallel edges. The resulting \(r\)-regular bipartite multigraph has a perfect matching by Hall's theorem. Indeed, for a set \(U\) on one side its \(r|U|\) incident edges all end in \(N(U)\), which can receive at most \(r|N(U)|\) edges. Remove a perfect matching and repeat at the successively smaller positive degrees. Restrict the resulting \(r\) matchings to the original edges. Each original column occurs once in every matching, since its degree was already \(r\).

Index these matchings, and also the rows, by \(\Z_r\). Let \(p_{i,j}\) be the unique color matched to column \(j\) in matching \(i\), and give cell \((i,j)\) vertex color \(p_{i,j}\). Within row \(i\) the colors are distinct, since the matching uses a color vertex at most once. Within column \(j\) the \(r\) colors are the different elements of \(P_j\). Thus adjacent vertices have different colors.

In column \(j\), color the edge joining distinct rows \(i,i'\) by
\[
                          p_{(i+i')/2,j},
\]
where the index is computed modulo the odd integer \(r\). For \(r=1\) there are no vertical edges. Otherwise division by two is a bijection. For fixed \(i\), as \(i'\) runs through the rows other than \(i\), the midpoint runs through exactly the indices other than \(i\). At \((i,j)\) the vertical edges therefore use \(P_j\setminus\{p_{i,j}\}\), the vertex uses \(p_{i,j}\), and the horizontal edges use the complement of \(P_j\). This verifies every incidence and every pair of adjacent edges. We have a total coloring attaining the lower bound \(q\).

For example, take \(r=3,s=4\), the first mixed-parity boundary case. In every row give the six edges \(01,02,03,12,13,23\) colors \(0,1,2,3,4,5\), respectively. One choice of the vertex array is
\[
                         (p_{i,j})=
                    \begin{pmatrix}
                         4&5&0&1\\
                         5&1&2&3\\
                         3&2&4&0
                    \end{pmatrix}.
\]
Indeed, its columns list the missing sets \(\{3,4,5\},\{1,2,5\},\{0,2,4\},\{0,1,3\}\), and each row has four distinct entries. In each column the three cells form a triangle. Giving a vertical edge the color of the third cell completes this six-color assignment. All six vertex classes have size two, as required by equality in \eqref{eq:threshold}.

Finally, if \(s\) is even and \(s>(r-1)^2\), apply the odd-column construction to \(R_{r,s+1}\). It uses \(r+(s+1)-1=q+1\) colors. Deleting one column and its incident edges gives a total coloring of \(R_{r,s}\). Inequality \eqref{eq:threshold} rules out \(q\) colors, so \(q+1\) is optimal. This argument also gives the usual complete-graph formula when \(r=1\), including the isolated vertex when \(s=1\).

\subsection{Two even part sizes}\label{sec:even-rook}
Assume \(2\le r\le s\) with \(r,s\) even. We give a single construction for \(s\ge4\), including \(r=s\).

\subsubsection*{A row with prescribed missing colors}
Let \(S\) be a set of \(s\) column labels and let \(\star\) be one extra color. For any \(s\)-cycle \(U\) on \(S\), we construct a proper edge coloring of \(K_S\) from \(S\cup\{\star\}\) in which the missing colors at \(j\) are \(j,U(j)\).

First label \(K_{s+2}\) by \(\Z_{s+1}\cup\{\infty\}\), with colors \(\Z_{s+1}\). Give a finite edge \(xy\) the color \((x+y)/2\) and give \(x\infty\) color \(x\). This is the cyclic one-factorization used in Proposition~\ref{prop:mid}, since every vertex sees each color once. Delete vertices \(0,1\). At a surviving vertex \(x\), let \(f(x)\) and \(g(x)\) be the colors of its deleted edges to \(0\) and \(1\), respectively. These are precisely the colors absent at \(x\). Both \(f\) and \(g\) are bijections onto \(T=\Z_{s+1}\setminus\{1/2\}\), since \(1/2\) is the color of \(01\).

The permutation \(g\circ f^{-1}\) on \(T\) is the cyclic translation \(c\mapsto c+1/2\) with the element \(1/2\) skipped. At a finite surviving vertex, \(g(x)=f(x)+1/2\). At \(\infty\), \(f(\infty)=0\) and \(g(\infty)=1\), which is the step that skips \(1/2\). Translation by \(1/2\) is a single cycle on \(\Z_{s+1}\) because \(1/2\) is a unit. Skipping one element gives a single cycle on \(T\). Choose a bijection \(\tau:T\to S\) conjugating this cycle to \(U\); it can be obtained by mapping the respective cycles in order. Relabel vertex \(x\) as \(\tau(f(x))\), relabel colors in \(T\) by \(\tau\), and relabel \(1/2\) by \(\star\). At column \(j=\tau(f(x))\) the missing colors are then \(j\) and \(U(j)\).

\subsubsection*{A pair of rows}
Write \(\ell=s-2\) and \(S=\{a,b,x_0,\ldots,x_{\ell-1}\}\). Use the two permutations
\[
 R=(a\,b)(x_0\,x_1\,\cdots\,x_{\ell-1}),\qquad
 U=(a\,x_0\,b\,x_1\,\cdots\,x_{\ell-1}).
\]
Put \(V=R\circ U\). Starting at \(a\), the orbit under \(V\) visits the \(x_j\) with odd \(j\) in increasing order, then \(b\), then the \(x_j\) with positive even \(j\) in increasing order, and finally \(x_0\) before returning to \(a\). This follows by applying \(U\) and then \(R\) at each step. When \(\ell=2\) the list of positive even indices is empty. Thus \(V\) is also an \(s\)-cycle. The sets
\[
 S_0=\{a\}\cup\{x_j:j\ \text{even}\},\qquad
 S_1=\{b\}\cup\{x_j:j\ \text{odd}\}
\]
both have size \(s/2\), and \(R\) exchanges them.

Use the preceding row construction with \(U\) in the first row and \(V\) in the second. Give their vertices in column \(j\) the respective colors \(U(j)\) and \(V(j)\), and give their joining edge color \(j\). In each row its vertex colors are distinct. The two vertex colors in each column lie in opposite sets \(S_0,S_1\), since \(V(j)=R(U(j))\). At each cell, its vertex, its horizontal edges, and its edge within the pair of rows use \(S\cup\{\star\}\) exactly once.

\subsubsection*{Combining the row pairs}
Make \(r/2\) copies of the colored pair of rows. Fix a cyclic order on each of \(S_0,S_1\). In copy \(h\), for \(0\le h<r/2\), apply to every color the permutation that fixes \(\star\) and shifts both cyclic orders by \(h\) positions. Keep the column labels fixed. At a given column the vertex colors from the first rows of the copies are distinct, since their shifts differ and \(r/2\le s/2\). The same holds for the second rows. The two collections lie in opposite sets \(S_0,S_1\), so the entire column has distinct vertex colors. At every cell the colors already assigned still exhaust \(S\cup\{\star\}\).

The pairing of the rows is a perfect matching of \(K_r\). Relabel a cyclic one-factorization of \(K_r\) so that one of its factors is this matching. Use each of the other \(r-2\) factors in every column for one new color. For \(r=2\) there are no such factors. Each cell now meets each new color once, and the row and column vertex colors are proper. The total number of colors is \((s+1)+(r-2)=r+s-1\).

It remains to consider \(R_{2,2}=C_4\). Write down its four vertices and four edges alternately in cyclic order. With three colors each three consecutive entries must be distinct because the outer two are either adjacent vertices or adjacent edges. The color at any position therefore agrees with the color three positions later. Since \(3\) is relatively prime to \(8\), this would give all positions the same color, a contradiction. Four colors suffice by coloring the cycle vertices alternately with two colors and the edges alternately with two further colors. This completes the proof of Theorem~\ref{thm:rook}.

\section{Concluding remarks}
For \(L(K_n)\), the absence of a perfect matching at orders \(n\equiv2,3\pmod4\) still permits a Type~I coloring because the vertex class of each color supplies precisely the vertices missed by its matching. For rook graphs the restriction on the size of an independent set can force Type~II. At the boundary \(r\) odd and \(s=(r-1)^2>0\), equality in \eqref{eq:threshold} forces every one of the \(q\) vertex color classes in any optimal coloring to contain exactly \(r-1\) cells. The construction realizes these class sizes. For example, \(R_{5,16}\) has an optimal coloring with twenty colors, each on four vertices, whereas \(R_{5,18}\) requires twenty-three colors.

The following corollary gives the precise form of Castonguay and Nigro's Conjecture~1 for rook graphs.

\begin{corollary}\label{cor:rook-conformability}
Let \(m,n\ge1\) with \((m,n)\ne(2,2)\). Then \(L(K_{m,n})\) is of Type~I if and only if it is conformable. The graph \(L(K_{2,2})\cong C_4\) is the unique conformable rook graph of Type~II.
\end{corollary}
\begin{proof}
Every Type~I rook graph is conformable by \eqref{eq:holes}. By Theorem~\ref{thm:rook}, a Type~II rook graph is either \(C_4\) or a mixed-parity graph \(R_{a,b}\) with \(a\) odd, \(b\) even and \(b>(a-1)^2\). A conformable coloring of such an \(R_{a,b}\) would partition its \(ab\) vertices into \(a+b-1\) even classes. Each class meets each of the \(a\) rows at most once, so its size is at most \(a-1\). This contradicts \eqref{eq:threshold}. The two bipartition classes of \(C_4\) both have size two, and the third color class may be empty. This gives a conformable coloring of \(C_4\), which is of Type~II.
\end{proof}

\appendix
\section{Finite assignments and verification}\label{app:verification}
The finite assignments can be formulated as constraint satisfaction problems. In Tables~\ref{tab:nine} and~\ref{tab:eleven}, the variables are entries of the row words. The link colors belong to the private color set. In Table~\ref{tab:eleven}, the temporary labels and the two angle colors of the shared triangle at ordinary root vertices are fixed. Impose \eqref{eq:dcheck} in every row and \eqref{eq:linkcheck} and \eqref{eq:rootcheck} for each listed ordered row pair. For Table~\ref{tab:eleven}, use the eleven-color versions of these conditions, add the temporary label in \eqref{eq:rootcheck} and impose \eqref{eq:spoke}. Each equality with \(\Gamma_q\) imposes that the \(q\) entries be pairwise distinct and lie in \(\{0,\ldots,q-1\}\). For each of \(n=7,10,11\), use one variable per root edge and angle with domain \(\{0,\ldots,2n-4\}\) and impose (V) and (I) directly.

The accompanying Python program \texttt{verify\_line\_graphs.py} embeds the two local assignments and the three complete colorings. Run \texttt{python verify\_line\_graphs.py} with Python~3. The program uses only the standard library and takes no input files. It checks (V) and (I) on the required rows and ordered row pairs, verifies the prescribed labels and shared triangle entries, and checks (V) and (I) at every root vertex and root edge of each complete assignment. The printed tables and their indexing rules specify the same checks.

\begin{table}[!htbp]
\centering\small
\caption{Total-coloring data for \(L(K_7)\) with 11 colors.}\label{tab:small-seven}
\begin{tabular}{@{}rl@{}}\toprule
Row & Coloring word\\\midrule
\certrow{7}{V}{253041304164182A29730}
\certrow{7}{0}{3A4694A86695780}
\certrow{7}{1}{7508148A567A590}
\certrow{7}{2}{290710619756980}
\certrow{7}{3}{2807139181A2650}
\certrow{7}{4}{25391371A4A2280}
\certrow{7}{5}{2A3513946462853}
\certrow{7}{6}{2A37437484576A9}
\bottomrule\end{tabular}
\end{table}

\begin{table}[!htbp]
\centering\small
\caption{Total-coloring data for \(L(K_{10})\) with 17 colors.}\label{tab:small-ten}
\begin{tabular}{@{}rl@{}}\toprule
Row & Coloring word\\\midrule
\certrow{10}{V}{3G405162B405162D951628306273F1E3A42C403054156}
\certrow{10}{0}{4F576AEC5F689BE697GDA8AEC9EC0G0GD18F}
\certrow{10}{1}{9D0B182G5D6GCBF6CF9GEFBAE8EG0709D1BA}
\certrow{10}{2}{3A071C2D081E27A6DF7GECGADFA90G0B81B9}
\certrow{10}{3}{380E1C2B471B28A1B293CCEFBD9G0F0D817E}
\certrow{10}{4}{3B4D1G274G1927C57293E283A9FC080EA1FB}
\certrow{10}{5}{3F4A1D2B485A2D95B283E6D37A394G0971CF}
\certrow{10}{6}{3C4B592F4C582A7576D396F3GAGC4D4BE1BC}
\certrow{10}{7}{3D475F2B4D5F6E75E6G3F6EAB8B84D7GA5E9}
\certrow{10}{8}{3849576A475C6F85C6FAE6A9CGG8DFE8B0D7}
\certrow{10}{9}{37405162405162C5162C362G39D3G4840051}
\bottomrule\end{tabular}
\end{table}

\begin{table}[!htbp]
\centering\small
\caption{Total-coloring data for \(L(K_{11})\) with 19 colors.}\label{tab:small-eleven}
\begin{tabular}{@{}rl@{}}\toprule
Row & Coloring word\\\midrule
\certrow{11}{V}{4G5061728350617283D617283C4728394F83B4I5E4H50A506061172}
\certrow{11}{0}{5B6H7F8DA6E7D8FIH7I8HDEF8AGIBDBAC909G0I0C11B2}
\certrow{11}{1}{9G0C1E2I36A7C8BHI798BDCF8BCFGHHFIE0D90E0A11G2}
\certrow{11}{2}{4B0A1C2930G1E2D3F7F8DAGE8DBIACGHCD09H0A0I11G2}
\certrow{11}{3}{490C1G2A35I1A2E3H1H2C3I48HBGCDEAB90DI0B0F11C2}
\certrow{11}{4}{495H1C2F35E1I293D6F2E3H42F3A49AGBE0HG0E0911C2}
\certrow{11}{5}{4E5D1F2G35D6G2A3B692B3I47F3I4G3I4C5D90H0H11F2}
\certrow{11}{6}{4F5C6E2H35G6A2I3F6B7C3I47C3F498D4954B5I0B11D2}
\certrow{11}{7}{4E5D6I2B35H6G793I6A7G3F47E8I498F4I59A5C5H61F2}
\certrow{11}{8}{495E6A7H35A6C7E3H6F7E8B47D8H4F8HDI5GB5EC966G2}
\certrow{11}{9}{4H5G6F7A35D6F798B6B7E8F47B8GEH8DAC5AED9CG60D7}
\certrow{11}{10}{495G6E7C8596A7B8C6B7H8DI7I8EAG8AHIFCD9EGB00A1}
\bottomrule\end{tabular}
\end{table}

\end{document}